\documentclass[11pt]{article}
\usepackage{amsmath,amssymb,amsthm,booktabs,xcolor}
\usepackage[T1]{fontenc}
\usepackage{lmodern}
\usepackage[margin=1in]{geometry}
\usepackage[hidelinks]{hyperref}
\usepackage{algorithm}
\usepackage{algpseudocode}
\algrenewcommand\algorithmicrequire{\textbf{Input:}}
\newtheorem{theorem}{Theorem}[section]

\newtheorem{lemma}[theorem]{Lemma}
\newtheorem{corollary}[theorem]{Corollary}
\theoremstyle{remark}
\newtheorem{remark}{Remark}[section]
\newtheorem{example}{Example}[section]
\newcommand{\R}{\mathbb R}
\newcommand{\opt}{\alpha^*}
\newcommand{\class}{\mathcal P}
\newcommand{\V}{\mathcal V}
\newcommand{\doiurl}[1]{\href{https://doi.org/#1}{\nolinkurl{#1}}}
\hypersetup{pdftitle={Minimax-Optimal Root Finding for Monotone Concave Functions},
  pdfauthor={Jiulin Wang, Hanzhi Chen, Yong Xia}}
\title{Minimax-Optimal Root Finding for Monotone Concave Functions}
\author{Jiulin Wang\thanks{School of Mathematical Sciences and LPMC, Nankai University, Tianjin, China. \texttt{wangjiulin@nankai.edu.cn}}
\and Hanzhi Chen\thanks{LMIB of the Ministry of Education, School of Mathematical Sciences, Beihang University, Beijing, China. \texttt{bychz@buaa.edu.cn}}
\and Yong Xia\thanks{Corresponding author. LMIB of the Ministry of Education, School of Mathematical Sciences, Beihang University, Beijing, China. \texttt{yxia@buaa.edu.cn}}}
\date{}
\begin{document}
\maketitle
\begin{abstract}
We study scalar root finding for concave decreasing functions with
slope magnitudes bounded away from zero and infinity.
Each exact query returns the function value and one supergradient.
Given a bound on the initial error, we determine the minimax error
rates after \(n\) queries among deterministic methods with unrestricted
memory and arbitrary scalar outputs.
Without assuming differentiability, the minimax error is
\(\exp(-n\log n+O(n))\).
Under uniform local H\"older smoothness of order \(s\in(1,4]\),
it is \(\exp(-\Theta(p_s^n))\), where \(p_s=s\) for \(s\le2\)
and \(p_s=1+\sqrt{s-1}\) for \(s>2\).
Classical Newton iteration attains these rates precisely for \(s\le2\).
A single safeguarded method based on two-point inverse Hermite
interpolation attains all these rates without knowing \(s\).
Its queries may cross the root while it retains a certified upper bound.
Given the slope and initial error bounds, the method certifies
the requested accuracy of this upper bound. For each fixed
\(1<s\le4\), this costs at most a constant number of queries
beyond the minimax budget.
In fractional programming, the upper bound is the best observed
feasible ratio. We prove matching lower bounds on its objective gap
for problems with a convex numerator and a positive linear denominator
when each query returns a parametric minimizer.
\end{abstract}



\section{Introduction}\label{sec:intro}

Let \(F:\R\to\R\) be concave and satisfy, for fixed \(0<m\le M<\infty\),
\begin{equation}\label{lip}
m(\beta-\alpha)\le F(\alpha)-F(\beta)\le M(\beta-\alpha)
\qquad(\alpha<\beta).
\end{equation}
Then \(F\) is Lipschitz continuous, strictly decreasing and bijective on \(\R\), with a unique root \(\opt\). 
At step \(k=0,1,\dots\), an exact first-order oracle
queried at \(\alpha_k\in\R\) returns \(y_k=F(\alpha_k)\)
and a supergradient \(-g_k\in\partial^+F(\alpha_k)\),
where \(g_k\in[m,M]\).
The supergradient inequality gives
\begin{equation}\label{supergrad}
F(\alpha)\le y_k-g_k(\alpha-\alpha_k)
\qquad(\alpha\in\R).
\end{equation}
The zero \(N_k=\alpha_k+y_k/g_k\) of this affine upper support
is an upper bound on \(\opt\). Classical Newton iteration uses
\(N_k\) as the next query point.

A principal motivation is fractional programming. In this setting,
a single parametric subproblem solve gives both the function value
and a supergradient, and \(N_k\) is the objective ratio at the
returned feasible point \cite{jag,dink,schaible}.
Each additional query thus requires another subproblem solve.
Interval methods maintain explicit bounds on the optimal ratio
\cite{ibaraki,pp}. Look-ahead methods use an additional trial
evaluation to accelerate Newton--Dinkelbach steps \cite{dad}.
Chen, Zheng, and Xia \cite{czx} use a two-point Newton--secant
formula and a return step when a trial crosses the root.
They analyze the average convergence order per iteration under
additional smoothness assumptions \cite[Theorem~3.14]{czx}.
Their formula uses both function values but only the current
supergradient.

Our two-point method uses both supergradients at no additional query cost.
Since \(\opt=F^{-1}(0)\), we evaluate the two-point cubic Hermite
interpolant of \(F^{-1}\) at zero, using supporting slopes in place
of derivatives when necessary. Our safeguard allows queries to cross
the root while retaining the smallest Newton upper bound obtained so far.

Under sufficient smoothness, two-point inverse cubic interpolation
can achieve the classical local order \(1+\sqrt3\) \cite{corless,vl},
while a three-point method can reach a local order of
approximately \(2.91\) \cite[Table~3]{vl}. For analytic functions,
Brent, Winograd, and Wolfe \cite{bww} establish a sharp upper bound
of \(3\) on the local order of methods using all past function
values and first derivatives.

Local convergence orders alone, however, do not determine the
accuracy attainable after \(n\) queries.
For a given smoothness class, we ask:
\begin{quote}
\itshape
Can our two-point method attain the minimax error rate
among deterministic methods with access to the entire
query history?
\end{quote}
The answer is affirmative for every class considered here.
We make three contributions.

\begin{enumerate}

\item \textbf{Minimax error rates.}
Let \(\V_n(s)\) be the infimum, over deterministic methods, of the
worst-case absolute error after \(n\) queries divided by the initial
error bound \(R\). The worst case ranges over all functions in the
class and all admissible supergradients. We prove matching bounds
\[
\V_n(s)=
\begin{cases}
\exp(-n\log n+O(n)), & s=1,\\[2mm]
\exp(-\Theta(p_s^n)), & 1<s\le4,
\end{cases}
\qquad
p_s=\min\{s,1+\sqrt{s-1}\}.
\]
Here \(s=1\) requires no differentiability, while \(s>1\) specifies
the order of uniform local H\"older smoothness.
The lower bounds allow arbitrary queries after the initial one
and arbitrary scalar outputs. Classical Newton iteration attains
these rates if and only if \(s\le2\).

\item \textbf{A safeguarded two-point method.}
Our method attains all these rates without knowing \(s\), using
only the two most recent evaluations to choose the next query.
A scalar projection preserves the local interpolation error bound.
Without differentiability assumptions, we prove a uniform bound
on the sum of successive error ratios, yielding global Q-superlinear
convergence and the upper bound for \(s=1\).

Both the last query point and the retained upper bound attain the
minimax rates. Given \(m,M,R\), the method can certify the accuracy
of the upper bound. For each fixed \(1<s\le4\), certification costs
at most a constant number of queries beyond the minimax budget.

\item \textbf{Minimax optimality in fractional programming.}
When the parametric value function belongs to the corresponding
class, the rates in item~1 also hold for the normalized gap between
the best observed feasible ratio and the optimal value.
The lower bounds hold for algorithms that may use the subproblem
minimizers themselves. A conjugate construction gives two instances
on a fixed compact interval with convex numerators and a positive
linear denominator. At each query, both return the same values
and the same unique minimizer.
\end{enumerate}

\paragraph{Related work.}
Gross and Johnson \cite{gj} study minimax
root finding for convex functions using function values alone.
For a fixed number of function and derivative evaluations,
Maistrovskii \cite{mai} proves local minimax optimality of Newton's
method for equations with Lipschitz continuous derivatives and
uniformly bounded inverse derivatives. Sikorski \cite{sikorski}
surveys the information-based complexity of nonlinear equations.
For convex scalar equations, Potra \cite{potra}, extending the
analysis of Ye \cite{ye}, obtains \(O(\log\log(1/\varepsilon))\)
bounds under twice differentiability and growth conditions.
Aravkin et al. \cite{aravkin} prove superlinear convergence of
exact secant and Newton methods for nonsmooth convex root finding
under a nondegeneracy condition. For the concave functions in
\eqref{lip}, we keep the first-order oracle fixed and determine
how smoothness affects the smallest worst-case error attainable
after \(n\) queries.

\section{The safeguarded two-point method}\label{sec:method}

We derive a correction to the Newton estimate from the two most recent
oracle evaluations and introduce a safeguard for global convergence.

\subsection{The Newton estimate and its correction}

Write \(\psi=F^{-1}\). If the oracle returns \(y=F(\alpha)\) and
a supergradient \(-g\), the supergradient inequality \eqref{supergrad}
applied at \(\psi(t)\) gives
\begin{equation}\label{support}
 \psi(t)\le\alpha+\frac{y-t}{g},
 \qquad \psi(y)=\alpha,\qquad \psi(0)=\opt.
\end{equation}
Such an upper support exists at every \(y\), so \(\psi\) is concave,
with \(-1/g\in\partial^+\psi(y)\subseteq[-1/m,-1/M]\).
Writing \(\tau_k:=1/g_k\) at the \(k\)th query gives
\begin{equation}\label{data}
 \psi(t)\le N_k-\tau_k t,
 \qquad N_k=\alpha_k+y_k\tau_k.
\end{equation}
Thus \(N_k-\opt\) is the vertical gap at zero between the supporting
line at \(y_k\) and \(\psi\). If \(\psi\) is \(C^2\) near zero, then
\(\psi'(y_k)=-\tau_k\) for small \(y_k\), and Taylor's formula gives,
as \(y_k\to0\),
\begin{equation}\label{newton}
 N_k-\opt = \psi(y_k)-y_k\psi'(y_k)-\psi(0)
          = -\tfrac12\psi''(0)y_k^2+o(y_k^2).
\end{equation}
This suggests the correction
\[
 H_k:=N_k-d_k,\qquad d_k\approx-\tfrac12\psi''(0)y_k^2
 \quad\text{in the smooth case}.
\]
Since the trial point \(H_k\) may fall below the root, we retain
\begin{equation}\label{best}
 U_k := \min_{0\le i\le k} N_i
\end{equation}
as a certified upper bound on \(\opt\).

\subsection{Inverse cubic Hermite interpolation and the update rule}

For \(k\ge1\) with \(\alpha_{k-1}\ne\alpha_k\), the residuals
\(a:=y_{k-1}\) and \(b:=y_k\) are distinct by \eqref{lip}.
The secant through \((a,\alpha_{k-1})\) and \((b,\alpha_k)\)
is \(y\mapsto S_k-T_k y\), where
\[
 T_k:=\frac{\alpha_k-\alpha_{k-1}}{a-b},\qquad
 S_k:=\frac{a\alpha_k-b\alpha_{k-1}}{a-b}.
\]
The unique polynomial \(P_k\) of degree at most three satisfying
\(P_k(y_i)=\alpha_i\) and \(P_k'(y_i)=-\tau_i\) for \(i=k-1,k\)
can be written in terms of the supporting lines in \eqref{data} and the secant:
\[
 P_k(y) = \frac{(y-b)^2(N_{k-1}-\tau_{k-1}y)
               +(y-a)^2(N_k-\tau_k y)
               -2(y-a)(y-b)(S_k-T_k y)}{(a-b)^2}.
\]
The interpolation conditions follow by substitution and differentiation
and require no differentiability of \(\psi\).
Evaluating at zero gives the trial point (cf.~\cite{corless})
\begin{equation}\label{cubic}
 H_k=P_k(0)=\frac{b^2N_{k-1}+a^2N_k-2abS_k}{(a-b)^2}.
\end{equation}
Using \(N_{k-1}-S_k=a(\tau_{k-1}-T_k)\) and \(S_k-N_k=b(T_k-\tau_k)\)
in \eqref{cubic} gives
\begin{equation}\label{cor}
 d_k=N_k-H_k
 =\left(\frac{b}{a-b}\right)^2
 \big[(2a-b)(T_k-\tau_k)-a(\tau_{k-1}-T_k)\big].
\end{equation}
By concavity, \(-T_k\) lies between \(-\tau_{k-1}\) and \(-\tau_k\).
If \(\psi\) is quadratic on an open interval containing \(0,a,b\),
the secant slope is their midpoint. Then \eqref{cor} gives
\[
 d_k=\frac{b^2}{2}\frac{\tau_{k-1}-\tau_k}{a-b}
    =-\tfrac12\psi''(0)b^2,
\]
exactly canceling the quadratic term in \eqref{newton}.

The interpolant need not preserve monotonicity or concavity.
The following example shows how the unguarded update
\(\alpha_{k+1}=H_k\) can stall.

\begin{example}\label{ex:overshoot}
Let \(F\) be the inverse of
\(\psi(y)=\min\{11-y,\,1-10y,\,-12y,\,53-74y\}\), so \(\opt=0\).
Starting from \(\alpha_0=13\) and \(\alpha_1=N_0=11\) gives
\[
 (y_0,\tau_0,N_0)=(-2,1,11),\qquad
 (y_1,\tau_1,N_1)=(-1,10,1).
\]
With \(S_1=9\), \eqref{cubic} gives \(\alpha_2=H_1=-21\).
The correction \(d_1=22\) exceeds twice the Newton step length
\(|N_1-\alpha_1|=10\).
At \(\alpha_2\), we have \((y_2,\tau_2,N_2)=(1,74,53)\) and
\(S_2=-5\), so \(\alpha_3=H_2=11>N_1\).
Since \(\alpha_3=\alpha_1\), the next interpolant uses the same
two points in reverse order. Thus \(\alpha_4=H_3=H_2=\alpha_3\),
and the denominator in \eqref{cubic} vanishes at the next step.
\end{example}

We project \(H_k\) onto \([N_k-|y_k|/(2g_k),N_k]\) to limit the
correction to half the Newton step length, then cap the result by
\(N_{k-1}\) to prevent a return above the previous Newton estimate.
Using \(N_{k-1}\) rather than \(U_k\) ensures that only the two
most recent evaluations determine the next query point.
Algorithm~\ref{alg:hermite} implements the projection by truncating
\(d_k\), with \([t]_+:=\max\{t,0\}\).

\begin{algorithm}[H]
\caption{Safeguarded two-point inverse Hermite method}
\label{alg:hermite}
\begin{algorithmic}[1]
\Require An initial point \(\alpha_0\in\R\).
\State Set \(U_{-1}:=+\infty\).
\For{\(k=0,1,\ldots\)}
    \State Query at \(\alpha_k\) to obtain \(y_k=F(\alpha_k)\)
           and a supergradient \(-g_k\).
    \State \textbf{if} \(y_k=0\) \textbf{then return} \(\alpha_k\).
    \State Set \(\tau_k:=1/g_k\),
           \(N_k:=\alpha_k+y_k\tau_k\), and
           \(U_k:=\min\{U_{k-1},N_k\}\).
    \If{\(k=0\)}
        \State Set \(\alpha_1:=N_0\).
    \Else
        \State Compute \(d_k\) by \eqref{cor} with
               \((a,b)=(y_{k-1},y_k)\) and set
        \begin{equation}\label{update}
          \delta_k := \min\!\left\{[d_k]_+,
                         \frac{|y_k|}{2g_k}\right\},
          \qquad
          \alpha_{k+1} := \min\{N_{k-1},N_k-\delta_k\}.
        \end{equation}
    \EndIf
\EndFor
\end{algorithmic}
\end{algorithm}

In Example~\ref{ex:overshoot}, \eqref{update} gives \(\alpha_2=-4\)
instead of \(-21\), with \(U_1=1\).
Each iteration requires one new query and \(O(1)\) scalar operations.
After \(n\) queries, the method may return either \(\alpha_{n-1}\)
or \(U_{n-1}\).

When \(m\) and \(M\) are known, \eqref{lip} and \eqref{best} give
\[
 L_k:=\alpha_k+\min\{y_k/m,y_k/M\}
 \le\opt\le U_k\le N_k.
\]
Since \(g_k\in[m,M]\), the width of \([L_k,U_k]\) satisfies
\[
 0\le U_k-\opt\le U_k-L_k\le(1/m-1/M)|y_k|.
\]
Thus the interval width certifies the error of \(U_k\), even when
\(\alpha_k\) lies outside the interval. The update \eqref{update}
itself requires neither \(m\) nor \(M\). We analyze the cost of
stopping on this certificate in Section~\ref{sec:minimax}.

\section{Global convergence and local rates}\label{sec:conv}

We analyze Algorithm~\ref{alg:hermite} for arbitrary choices of
\(-g_k\in\partial^+F(\alpha_k)\).
Write \(E_k:=|\alpha_k-\opt|\), \(t_k:=|y_k|\),
\(D_k:=N_k-\opt\), and \(K:=M/m\).
By \eqref{lip}, \(mE_k\le t_k\le ME_k\).
If \(y_k=0\), set \(\alpha_j=N_j=L_j=U_j=\opt\) and \(y_j=0\)
for all \(j\ge k\).

\subsection{Global superlinear convergence}

We prove global Q-superlinear convergence in two steps.
The geometric estimate below uses only the safeguard and holds
from any starting index. We then use the Hermite formula to bound
the correction in terms of the variation of the supporting slopes.

\begin{lemma}\label{geom}
Consider Algorithm~\ref{alg:hermite} with
\(d_k=N_k-H_k\) for arbitrary \(H_k\in\R\), \(k\ge1\).
The iteration is well defined.
With \(\rho:=1-1/(2K)\), every step \(k\ge0\) with
\(y_k\ne0\) satisfies
\begin{equation}\label{stepbound}
 E_{k+1}\le
 \begin{cases}
   \rho E_k, & \text{if }\alpha_k>\opt
                    \text{ or }\alpha_{k+1}\le\opt,\\
   K E_k, & \text{if }\alpha_k<\opt<\alpha_{k+1}.
 \end{cases}
\end{equation}
Moreover, there exist constants \(C_0\ge1\) and
\(\theta\in(0,1)\), depending only on \(m\) and \(M\),
such that for all \(j\ge i\ge0\),
\begin{equation}\label{tail}
 E_j\le C_0\theta^{j-i}E_i,\qquad
 t_j\le C_0\theta^{j-i}t_i.
\end{equation}
\end{lemma}

\begin{proof}
Suppose \(\alpha_0,\ldots,\alpha_k\) are well defined and \(y_k\ne0\).
We always have \(\alpha_{k+1}\le N_k\).
If \(\alpha_{k+1}<\opt\), then \(k\ge1\) and
\(\alpha_{k+1}=N_k-\delta_k\), since \(N_{k-1}\ge\opt\).

\emph{Case 1 (\(\alpha_k>\opt\)).}
Here \(t_k\tau_k=E_k-D_k\ge E_k/K\), so
\(\alpha_{k+1}\le N_k<\alpha_k\).
If \(\alpha_{k+1}\ge\opt\), then \(E_{k+1}\le D_k\le\rho E_k\).
Otherwise \(E_{k+1}=\delta_k-D_k\le t_k\tau_k/2\le E_k/2\).

\emph{Case 2 (\(\alpha_k<\opt\)).}
Here \(E_k/K\le t_k\tau_k=E_k+D_k\le KE_k\).
If \(\alpha_{k+1}\ge\opt\), then \(E_{k+1}\le D_k\le KE_k\),
with \(E_{k+1}=0\) if \(\alpha_{k+1}=\opt\).
Otherwise \(\alpha_{k+1}\ge\alpha_k+t_k\tau_k/2>\alpha_k\),
so \(E_{k+1}\le\rho E_k\) and
\begin{equation}\label{lower}
 D_k<\delta_k\le\frac{E_k+D_k}{2},
 \qquad\text{so}\quad D_k<E_k.
\end{equation}

Thus \eqref{stepbound} holds and \(\alpha_{k+1}\ne\alpha_k\).
By \eqref{lip}, \(y_{k+1}\ne y_k\), so the next correction
\eqref{cor} is well defined whenever needed. This completes the induction.

Only crossings from below can increase the error.
We show that \(E_r\le\rho E_p\) whenever \(p<r\),
\(\alpha_p,\alpha_r>\opt\), and \(\alpha_s<\opt\) for \(p<s<r\).
For \(r=p+1\) use \eqref{stepbound}, and for \(r=p+2\) use
\(\alpha_{p+2}\le N_p\) and \(D_p\le\rho E_p\).
If \(r\ge p+3\), Case~1 and \eqref{lower} give
\(D_{p+1}<E_{p+1}\le E_p/2\).
For \(p<s\le r-2\), we have \(\alpha_s<\alpha_{s+1}<\opt\).
Concavity gives \(g_s\le g_{s+1}\), so \eqref{supergrad} yields
\[
 N_{s+1}\le\alpha_{s+1}
 +\frac{g_s}{g_{s+1}}(N_s-\alpha_{s+1})\le N_s.
\]
Hence \(E_r\le D_{r-1}\le D_{p+1}<E_p/2\le\rho E_p\).

For \(n:=j-i\) steps with \(E_j>0\), let \(\ell\) count the crossings
from below. By \eqref{stepbound},
\[
 E_j\le\rho^{n-\ell}K^\ell E_i.
\]
If \(\ell\ge1\), the first crossing leaves error at most \(KE_i\),
and each subsequent crossing leaves at most \(\rho\) times the error
after the preceding crossing, by the comparison above.
The error cannot increase after the last crossing from below, so
\[
 E_j\le K\rho^{\ell-1}E_i\qquad(\ell\ge1).
\]
Choose \(\eta\in(0,1)\) so that
\(\theta:=\max\{\rho^{1-\eta}K^\eta,\rho^\eta\}<1\).
Using the first bound for \(\ell\le\eta n\) and the second otherwise
gives \(E_j\le(K/\rho)\theta^n E_i\), proving \eqref{tail} by \eqref{lip}.
\end{proof}

After the first Newton step, classical Newton iteration approaches
the root monotonically. Our queries may cross the root repeatedly.
At a nonsmooth root, the supporting slopes on opposite sides can
remain separated. The residuals in the Hermite correction control
the effect of these slope changes on the error.

\begin{theorem}\label{global}
For any \(\alpha_0\in\R\), Algorithm~\ref{alg:hermite}
either terminates finitely at the root or converges
Q-superlinearly to \(\opt\).
In fact, there exists a constant \(C>0\), depending
only on \(m\) and \(M\), such that
\begin{equation}\label{sum}
 \sum_{k:E_k>0}\frac{E_{k+1}}{E_k}\le C,\qquad
 E_n\le E_0\left(\frac{C}{n}\right)^n
 \quad(n\ge1).
\end{equation}
\end{theorem}

\begin{proof}
For \(E_k>0\), compare the relative Newton error with the actual error ratio,
\[
 q_k:=\frac{D_k}{E_k},\qquad r_k:=\frac{E_{k+1}}{E_k}.
\]
We first prove summability of the relative Newton errors \(q_k\).
For \(\sigma=\pm1\), define
\[
 u_\sigma(t):=-\psi(\sigma t)\quad(t\ge0),\qquad
 l_\sigma(t):=\frac{u_\sigma(t)-u_\sigma(0)}{t}\quad(t>0).
\]
By convexity of \(u_\sigma\) and \eqref{lip}, \(l_\sigma\) is
nondecreasing with \(|l_\sigma|\le1/m\).
If \(y_k=\sigma t_k\), then \(\sigma\tau_k\in\partial u_\sigma(t_k)\).
Evaluating the subgradient inequality at \(2t_k\) gives
\begin{equation}\label{slope}
 0\le\frac{D_k}{t_k}
 =\sigma\tau_k-l_\sigma(t_k)
 \le 2\big[l_\sigma(2t_k)-l_\sigma(t_k)\big].
\end{equation}
Choose an integer \(J\ge1\) with \(C_0\theta^J<1/2\).
Group indices by the sign of \(y_k\) and \(k\bmod J\).
For \(i<j\) in one group, \eqref{tail} gives \(2t_j<t_i\).
Thus the intervals \([t_k,2t_k]\) are disjoint within each group,
and the increments of \(l_\sigma\) sum to at most \(2/m\).
Since \(q_k\le MD_k/t_k\), summing \eqref{slope} over the
\(2J\) groups gives \(\sum_k q_k\le8JK\).

Now \(r_0=q_0\) if \(E_0>0\), since \(\alpha_1=N_0\).
For \(k\ge1\), write \(a=y_{k-1}\), \(b=y_k\),
\(A=\max\{|a|,|b|\}\), and \(\Delta_k=|\tau_{k-1}-\tau_k|\).
If \(ab<0\), then \(|a-b|\ge A\).
If \(ab>0\), \eqref{stepbound} and \eqref{lip} give
\(|a-b|\ge m(E_{k-1}-E_k)\ge m(1-\rho)E_{k-1}\ge(1-\rho)A/K\).
Since \(T_k\) lies between \(\tau_{k-1}\) and \(\tau_k\),
using \(|2a-b|\le3A\) in \eqref{cor} gives
\begin{equation}\label{delta}
 0\le\delta_k\le |d_k|
 \le \frac{3Ab^2}{(a-b)^2}\Delta_k
 \le C\frac{b^2}{A}\Delta_k,
\end{equation}
where \(C\) depends only on \(m,M\) and may vary below.
By \eqref{update}, \(E_{k+1}\le D_k+\delta_k\), and \eqref{lip} gives
\[
 \frac{b^2}{AE_k}
 =\frac{|b|}{E_k}\min\{1,|b|/|a|\}
 \le M\min\{1,Kr_{k-1}\}\le MK\min\{1,r_{k-1}\}.
\]
Thus
\begin{equation}\label{rr}
 r_k\le q_k+C\min\{1,r_{k-1}\}\Delta_k,
 \qquad k\ge1.
\end{equation}

For steps on one side of the root we can sum the slope changes
over disjoint intervals. At crossings we use the factor
\(\min\{1,r_{k-1}\}\) in \eqref{rr}. We treat crossings from below
first, since their errors are bounded by the Newton errors.
First, if \(ab>0\), then \(t_k<t_{k-1}\).
Group these indices by the sign of \(b\) and \(k\bmod(J+1)\).
For \(i<j\) in one group, \(j-1-i\ge J\), so \(t_{j-1}<t_i\)
by \eqref{tail}. Thus the intervals \([t_k,t_{k-1}]\) are disjoint
within each group, and monotonicity of the supporting slopes
bounds \(\sum\Delta_k\) there by \(1/m\).

Second, if \(\alpha_{k-1}<\opt<\alpha_k\), then \(\alpha_k\le N_{k-1}\)
gives \(r_{k-1}\le q_{k-1}\).
As \(\Delta_k\le1/m\), we have \(r_k\le q_k+(C/m)q_{k-1}\).
These two cases cover every \(k\ge1\) with \(\alpha_k>\opt\),
so including \(r_0=q_0\) when defined gives
\(\sum_{k:\alpha_k>\opt}r_k\le C\).

Third, if \(\alpha_{k-1}>\opt>\alpha_k\), then \(r_{k-1}\)
already occurs in this last sum. Hence \eqref{rr} and
\(\Delta_k\le1/m\) give \(\sum_{k:E_k>0}r_k\le C\).
Thus \(r_k\to0\) unless the method terminates.
For \(E_n>0\), the arithmetic--geometric mean inequality gives
\[
 \frac{E_n}{E_0}=\prod_{k=0}^{n-1}r_k
 \le\left(\frac1n\sum_{k=0}^{n-1}r_k\right)^n\le(C/n)^n.
\]
\end{proof}

\begin{remark}
Q-superlinear convergence alone allows an arbitrarily long
initial phase of slow convergence. By \eqref{sum}, for any
\(\varepsilon>0\), at most \(C/\varepsilon\) steps with \(E_k>0\)
satisfy \(E_{k+1}\ge\varepsilon E_k\), uniformly over all admissible
functions and oracle responses.

Lemma~\ref{geom} uses only the safeguard.
The only property of the Hermite formula used in
Theorem~\ref{global} is \eqref{delta}. Under the same safeguard,
any correction satisfying \(0\le\delta_k\le C_\delta(b^2/A)\Delta_k\)
with a uniform \(C_\delta\) gives \eqref{sum} with a constant
depending only on \(m,M,C_\delta\).
\end{remark}

\subsection{Local convergence rates under H\"older smoothness}
\label{sec:smooth}

We now use the approximation properties of cubic Hermite interpolation.
Write \(1<s=j+\nu\le4\), where \(j\in\{1,2,3\}\) and \(0<\nu\le1\).
In \(C^{j,\nu}\), the \(j\)th derivative is H\"older continuous
with exponent \(\nu\), so integer \(s\) corresponds to \(C^{s-1,1}\).
By \eqref{lip} and the inverse function theorem,
\(F\in C^{j,\nu}\) near \(\opt\) if and only if
\(\psi\in C^{j,\nu}\) near zero.

For the two-step estimates below, we say that \(\{e_k\}\) has
R-order at least \(p>1\) if \(0\le e_k\le C\exp(-cp^k)\)
for all \(k\ge0\) and some \(c,C>0\).

\begin{theorem}\label{smooth}
Suppose \(F\in C^{j,\nu}\) near \(\opt\).
For all sufficiently large \(k\), the errors of
Algorithm~\ref{alg:hermite} satisfy
\begin{equation}\label{rec}
 E_{k+1}\le
 \begin{cases}
   C E_k^s, & 1<s\le2,\\
   C E_k^2 E_{k-1}^{s-2}, & 2<s\le4.
 \end{cases}
\end{equation}
For \(1<s\le2\), this gives Q-order at least \(s\)
for \(\{\alpha_k\}\).
For all \(1<s\le4\), both \(\{\alpha_k\}\) and
\(\{U_k\}\) converge to \(\opt\) with R-order at least
\begin{equation}\label{rate}
 p_s:=
 \begin{cases}
   s, & 1<s\le2,\\
   1+\sqrt{s-1}, & 2<s\le4.
 \end{cases}
\end{equation}
\end{theorem}

\begin{proof}
Assume the method does not terminate, as otherwise the claims are immediate.

\emph{Effect of the safeguard.}
Since \(\psi'\) is locally H\"older continuous with exponent
\(\min\{s-1,1\}\) near zero, Taylor's formula gives
\(0\le D_k=\psi(y_k)-y_k\psi'(y_k)-\psi(0)\le Ct_k^{\min\{s,2\}}\)
for large \(k\). Thus \(D_k=o(t_k)\), and \(\tau_k\ge1/M\)
ensures that \([N_k-t_k\tau_k/2,\min\{N_{k-1},N_k\}]\)
eventually contains \(\opt\). Since \eqref{update} then projects
\(H_k\) onto this interval,
\begin{equation}\label{safe}
 E_{k+1}\le |H_k-\opt|.
\end{equation}

\emph{Interpolation error.}
Let \(P\) be the degree-\(j\) Taylor polynomial of \(\psi\) at zero
and \(w:=\psi-P\). Taylor's theorem for \(\psi\) and \(\psi'\)
gives \(|w(t)|+|tw'(t)|\le C|t|^s\) near zero.
Since \(j\le3\), \eqref{cubic} reproduces \(P(0)=\opt\).
Write \(a=y_{k-1}\), \(b=y_k\), and \(A=\max\{|a|,|b|\}\).
The tangent intercepts for \(w\) are \(w(t)-tw'(t)\) at \(t=a,b\),
and the secant intercept is \((aw(b)-bw(a))/(a-b)\).
By linearity and \(|a-b|\ge cA\) from the proof of Theorem~\ref{global},
\begin{align}
 |H_k-\opt|
 &\le\frac{C}{|a-b|^2}\left(
 b^2|a|^s+a^2|b|^s+
 \frac{|ab|}{|a-b|}(|a||b|^s+|b||a|^s)\right)\notag\\
 &\le\frac{C}{A^2}(b^2|a|^s+a^2|b|^s)
 \le C\big(|b|^s+b^2A^{s-2}\big).\label{rem}
\end{align}
Since \(A\ge|b|\), the first term dominates for \(s\le2\)
and the second for \(s>2\). Now \(|b|\le ME_k\) and
\(A\le M\max\{E_{k-1},E_k\}\le MK E_{k-1}\) by \eqref{stepbound},
so \eqref{safe} and \eqref{rem} yield \eqref{rec}.

\emph{Convergence order.}
For \(s\le2\) the bound in \eqref{rec} depends only on the current
error. For \(s>2\) the preceding error supplies the extra factor
\(E_{k-1}^{s-2}\). To see how this changes the order, choose
\(B>0\) with \(CB^{1-s}\le1\) and put \(z_k:=-\log(BE_k)\),
so \(z_k\ge1\) eventually. For \(s\le2\), \eqref{rec} gives
\(z_{k+1}\ge sz_k\). For \(s>2\), it gives
\[
 z_{k+1}\ge2z_k+(s-2)z_{k-1},\qquad p_s^2=2p_s+s-2.
\]
In both cases induction gives \(z_k\ge cp_s^k\) for all large \(k\).
The same R-order bound holds for \(U_k\) since
\(0\le U_k-\opt\le D_k\le KE_k\).
\end{proof}

Under additional smoothness and nondegeneracy assumptions,
we can determine the exact Q-order and the sign of the error.

\begin{corollary}\label{sign}
Suppose \(\psi\) is \(C^4\) near zero with
\(\psi''(0)<0\) and \(\psi^{(4)}(0)\ne0\),
and set \(\tau_*:=-\psi'(0)\).
If Algorithm~\ref{alg:hermite} does not terminate
finitely, then the safeguard is eventually inactive
and the iterates satisfy
\begin{equation}\label{signed}
 \lim_{k\to\infty}
 \frac{\alpha_{k+1}-\opt}{E_k^2E_{k-1}^2}
 =-\frac{\psi^{(4)}(0)}{24\tau_*^4}=:\gamma.
\end{equation}
In particular, \(\{\alpha_k\}\) converges to \(\opt\)
with exact Q-order \(p=1+\sqrt3\), from below if
\(\psi^{(4)}(0)>0\) and from above if
\(\psi^{(4)}(0)<0\).
\end{corollary}

\begin{proof}
For \(a=y_{k-1}\), \(b=y_k\), and all large \(k\), the Hermite remainder gives
\[
 H_k-\opt=-\frac{\psi^{(4)}(\xi_k)}{24}a^2b^2
\]
for some \(\xi_k\) in the convex hull of \(\{0,a,b\}\).
Since \(\psi''(0)<0\), \eqref{newton} gives \(D_k=\Theta(b^2)\)
and \(D_{k-1}=\Theta(a^2)\). Thus \(H_k-\opt\) is both
\(o(D_k)\) and \(o(D_{k-1})\), while \(N_k-H_k=o(|b|)\).
Since \(\tau_k\ge1/M\), eventually
\[
 N_k-|b|\tau_k/2<H_k<\min\{N_{k-1},N_k\},
\]
so \(\alpha_{k+1}=H_k\).
Now \(\xi_k\to0\) and \(E_k/t_k\to-\psi'(0)=\tau_*\) give \eqref{signed}.

Setting \(z_k:=\log(E_k/E_{k-1}^p)\) and using \(p^2=2p+2\)
in \eqref{signed} yields
\[
 z_{k+1}=\log|\gamma|+(2-p)z_k+o(1).
\]
Since \(|2-p|<1\), \(z_k\to\log|\gamma|/(p-1)\), so
\(E_{k+1}/E_k^p\to|\gamma|^{1/(p-1)}\in(0,\infty)\).
\end{proof}

\begin{remark}
Under the assumptions of Corollary~\ref{sign}, additional smoothness
does not increase the exact Q-order \(1+\sqrt3\) of a nonterminating run.
With sufficient smoothness, interpolation at three or more points can
achieve higher local orders approaching \(3\) as the number of points
increases \cite{bww,vl}. We restrict our minimax analysis to \(1\le s\le4\).
\end{remark}

\section{Minimax error rates}\label{sec:lower}

What is the smallest worst-case error a deterministic algorithm
can guarantee after \(n\) queries? The bound \eqref{sum} is already
uniform in the function and the oracle responses. For smooth functions,
both the constant in \eqref{rec} and the time needed to enter its
range of validity could depend on the instance. We therefore fix a
common smoothness neighborhood and common derivative bounds.
We compare the resulting guarantees with what can be achieved using
the entire query history.

Fix \(0<m<M\), an initial query \(\alpha_0\), and \(R>0\).
Let \(\class_1\) consist of all concave \(F:\R\to\R\) satisfying
\eqref{lip} and \(|\alpha_0-\opt|\le R\).
For \(1<s=j+\nu\le4\) as in Section~\ref{sec:smooth}, fix \(r,L>0\).
Let \(\class_s\) consist of those \(F\in\class_1\) whose inverses
\(\psi=F^{-1}\) satisfy, on \([-r,r]\),
\begin{equation}\label{uniform}
 \psi\in C^{j,\nu},\qquad [\psi^{(j)}]_\nu\le L,\qquad
 \|\psi^{(i)}\|_\infty\le L\quad(2\le i\le j).
\end{equation}
Here \([u]_\nu:=\sup_{a\ne b}|u(a)-u(b)|/|a-b|^\nu\) on this interval.
The first derivative bound follows from \eqref{lip}.

A deterministic algorithm \(\mathcal A\) may use the class parameters,
the budget \(n\), and all past queries, values, and supergradients.
After the first query \(\alpha_0\), all queries and the final estimate
\(\widehat\alpha_n\) may be arbitrary real numbers.
The minimax error relative to \(R\) is
\begin{equation}\label{minimax}
 \V_n(s):=\inf_{\mathcal A}\ \sup_{F\in\class_s}\ \sup_{\mathcal O}
 \frac{|\widehat\alpha_n(\mathcal A,F,\mathcal O)-\opt(F)|}{R},
\end{equation}
where \(\mathcal O\) ranges over all admissible choices of a supergradient
at each query. We first construct pairs of indistinguishable instances
for the lower bounds in Theorem~\ref{optimal}.

\subsection{Indistinguishable instances}
\label{sec:instances}

If two functions give the same replies, a deterministic algorithm
makes the same queries and returns the same estimate on both.
A separation of \(h\) between their roots forces an error of at least
\(h/2\) on one of them. We construct the replies as the queries are
made. Each change preserves every earlier reply, so at the end two
fixed functions reproduce the entire record.

We work in inverse coordinates. If \(\psi(y)=\alpha\) and
\(v\in\partial^+\psi(y)\), then
\(1/v\in\partial^+F(\alpha)\). Thus we can change the root \(\psi(0)\)
without changing past replies by preserving the values and selected
supergradients of \(\psi\) at all observed residuals.

For \(\class_1\), we divide a fixed change in slope among \(n\)
queries and one final perturbation. Each share lets us move the
root by a fraction of order \(1/n\) of the current residual scale
without disturbing earlier replies.

\begin{lemma}\label{lem:nonsmoothlower}
For any deterministic algorithm making \(n\) queries,
there exist two functions in \(\class_1\) that admit
identical oracle responses to all \(n\) queries and
whose roots are separated by at least \(R(c/n)^n\),
where \(c>0\) depends only on the class parameters.
\end{lemma}

\begin{proof}
Choose \(\ell\in(1/M,1/m)\), set \(\beta:=\alpha_0-R/2\), and let
\(\omega:=\eta/(n+1)\) for a sufficiently small fixed \(\eta\in(0,1]\).
Starting from \(\psi_0(y):=\beta-\ell y-\sum_{i=0}^n\omega|y|\),
replace one copy of \(|y|\) at a time by the convex \(C^1\) function
\[
 \phi_t(y):=
 \begin{cases}
 (y^2+t^2)/(2t),& |y|\le t,\\
 |y|,& |y|>t,
 \end{cases}
 \qquad 0<t\le R.
\]
Each replacement preserves concavity and all values and slopes for
\(|y|\ge t\). Since \(|\phi_t'|\le1\), the supporting slopes stay in
\([-\ell-\eta,-\ell+\eta]\subset[-1/m,-1/M]\).
The root decreases by \(\omega t/2\) per replacement and by at most
\(\eta R/2\) in total, so \(|\alpha_0-\opt|\le R\).

Start with \(b_0:=R\) and maintain \(|y_i|\ge b_k>0\) for \(i<k\).
After \(\alpha_k\) is chosen, take \(t\in\{b_k/2,b_k\}\) to maximize
the distance of the new root from \(\alpha_k\).
Both choices preserve all past replies and their roots differ by
\(\omega b_k/4\). For the updated inverse \(\psi\), set
\(y_k:=\psi^{-1}(\alpha_k)\). By \eqref{lip},
\[
 |y_k|\ge m|\alpha_k-\psi(0)|\ge m\omega b_k/8,\qquad
 b_{k+1}:=\min\{b_k/2,|y_k|\}\ge c_0\omega b_k,
\]
where \(c_0:=\min\{1/2,m/8\}\).
Since \(y_k\ne0\), we can return \(y_k\) and \(1/\psi'(y_k)\).

Replacing the last copy by \(\phi_{b_n}\) preserves all \(n\) replies.
The roots before and after this replacement differ by
\[
 \frac{\omega b_n}{2}\ge R\frac{\omega}{2}(c_0\omega)^n
 \ge R\left(\frac cn\right)^n
\]
for some \(c>0\), since \((\omega/2)^{1/n}\to1\).
\end{proof}

For \(s>1\), differentiability at zero rules out the slope jump above.
We instead use smooth perturbations matching the two scales in \eqref{rec}.

\begin{lemma}\label{lem:smoothlower}
Let \(1<s\le4\).
For any deterministic algorithm making \(n\) queries,
there exist two functions in \(\class_s\) that admit
identical oracle responses to all \(n\) queries and
whose roots are separated by at least
\(R\exp(-Cp_s^n)\), where \(p_s\) is given by
\eqref{rate} and \(C>0\) depends only on the class
parameters.
\end{lemma}

\begin{proof}
\emph{Base function.}
To preserve concavity, we choose a base function whose negative
second derivative can absorb the curvature of each perturbation.
A quadratic suffices for \(s\ge2\). For \(1<s<2\) we allow the
curvature to grow like \(|y|^{s-2}\) near zero.
With \(\ell,\beta\) as in Lemma~\ref{lem:nonsmoothlower}, set
\(q:=\min\{s,2\}\) and \(\psi_0(y):=\beta-\ell y-d|y|^q\) for
\(|y|\le2r\). Extend \(\psi_0\) along its endpoint tangents, choosing
\(d>0\) small enough that the slope bounds and the inequalities in
\eqref{uniform} hold strictly. All perturbations are supported in
\((-r,r)\), leaving the affine tails fixed.

\emph{Preserving the observations.}
Fix \(0<r_0<\min\{r,1\}/2\) and \(\chi\in C^\infty(\R;[0,1])\)
supported in \((-1,1)\) with \(\chi=1\) on \([-1/2,1/2]\).
For \(0\le k\le n\), let \(B\le A\) be the two smallest elements of
\(\{r_0,r_0,|y_0|,\ldots,|y_{k-1}|\}\), counting multiplicity.
Take \(\hat y\) to be a residual of modulus \(B\), or \(r_0\) if \(B=r_0\).
The construction below keeps \(B>0\).

A perturbation supported in \((-B,B)\) misses every previous
residual. We can enlarge the support to \((-A,A)\) if we preserve
the value and slope at the only possible interior observation,
\(\hat y\). A double zero there enforces both conditions. We use
\begin{equation}\label{bump}
 \varphi_k(y):=
 \begin{cases}
 B^s\chi(y/B),&1<s\le2,\\
 A^{s-2}(y-\hat y)^2\chi(y/A),&2<s\le4.
 \end{cases}
\end{equation}
In both cases \(\varphi_k\) and \(\varphi_k'\) vanish at all past
residuals, including those on the boundary of the support. At zero,
\begin{equation}\label{scale}
 \varphi_k(0)=\max\{B^s,B^2A^{s-2}\}=
 \begin{cases}
 B^s,&1<s\le2,\\
 B^2A^{s-2},&2<s\le4.
 \end{cases}
\end{equation}

The ratio of the second candidate scale to the first is
\((A/B)^{s-2}\). Enlarging the support can therefore increase the
displacement precisely when \(s>2\) and \(A>B\).

\emph{Uniform bounds and concavity.}
The factor \(A^{s-2}\) compensates for the two powers of \(A\)
in the quadratic factor after rescaling. Write
\(\varphi_k(y)=\lambda^s W(y/\lambda)\), with
\((\lambda,W)=(B,\chi)\) or \(\lambda=A\) and
\(W(t)=(t-\hat y/A)^2\chi(t)\).
Since \(|\hat y/A|\le1\), the derivatives of \(W\) of each fixed order
are uniformly bounded. Thus \(\|\varphi_k^{(i)}\|_\infty
\le C\lambda^{s-i}\) for \(0\le i\le j\) and
\([\varphi_k^{(j)}]_\nu=[W^{(j)}]_\nu\le C\) on \(\R\).
For \(s\le2\), \(\varphi_k''\) vanishes outside
\(B/2\le|y|\le B\), where \(|\varphi_k''|\le CB^{s-2}\le C|y|^{s-2}\).
For \(s>2\), \(\|\varphi_k''\|_\infty\le CA^{s-2}\le C\).
Hence
\[
 |\varphi_k''(y)|\le C|y|^{q-2}\le C'(-\psi_0''(y)),
 \qquad 0<|y|<2r.
\]
Subtracting perturbations with nonnegative coefficients of sufficiently
small total sum preserves concavity on both sides of zero, hence globally
by continuity of the first derivative. The uniform bounds and strict
inequalities above also preserve the slope bounds, \eqref{uniform},
and \(|\alpha_0-\opt|\le R\).

\emph{Choosing the replies.}
Set \(\eta_k:=\eta 2^{-k-1}\) and \(h_k:=\eta_k\varphi_k(0)\)
for \(0\le k\le n\), with \(\eta>0\) small.
For \(k<n\), once \(\alpha_k\) is chosen, take
\(\psi_{k+1}=\psi_k-c_k\varphi_k\) with
\(c_k\in\{\eta_k,2\eta_k\}\) maximizing
\(|\alpha_k-\psi_{k+1}(0)|\). The coefficients sum to at most
\(2\eta\), including the final perturbation.
The candidate roots differ by \(h_k\), so \(y_k:=\psi_{k+1}^{-1}(\alpha_k)\)
satisfies
\begin{equation}\label{avoid}
 |y_k|\ge m|\alpha_k-\psi_{k+1}(0)|
 \ge mh_k/2>0.
\end{equation}
We return \(y_k\) and \(1/\psi_{k+1}'(y_k)\).
After \(n\) queries, \(\psi_n\) and \(\psi_n-\eta_n\varphi_n\)
preserve the entire record and their roots differ by \(h_n\).

\emph{Root separation.}
The two smallest residual magnitudes need not come from the last
two queries. To bound \(h_n\) uniformly over all query strategies,
we control the two largest logarithmic reductions attained so far
by a nondecreasing sequence. Set
\(z_i:=\log(r_0/\min\{r_0,|y_i|\})\) and \(Z_{-2}=Z_{-1}:=0\).
For \(0\le k\le n\), define
\[
 Z_k:=C_1(k+1)+
 \begin{cases}
 sZ_{k-1},&1<s\le2,\\
 2Z_{k-1}+(s-2)Z_{k-2},&2<s\le4.
 \end{cases}
\]
For sufficiently large \(C_1\), we claim \(z_k\le Z_k\) for \(k<n\)
and \(-\log h_k\le Z_k\) for \(k\le n\).
Suppose \(z_i\le Z_i\) for \(i<k\).
The two largest entries of \(\{0,0,z_0,\ldots,z_{k-1}\}\) are
\(\log(r_0/B)\) and \(\log(r_0/A)\).
They are bounded by \(Z_{k-1}\) and \(Z_{k-2}\), respectively,
since \(Z_i\) is nondecreasing and at most one entry can exceed \(Z_{k-2}\).
Thus \eqref{scale} gives
\[
 -\log h_k\le Z_k-C_1(k+1)-\log(\eta_k r_0^s).
\]
As \(-\log(\eta_k r_0^s)=O(k+1)\) and, for \(k<n\),
\eqref{avoid} gives \(z_k\le\max\{0,-\log h_k+\log(2r_0/m)\}\),
this proves the claim by induction.

Dividing by \(p_s^k\) gives a convex combination of preceding normalized
terms plus \(C_1(k+1)/p_s^k\), since \(p_s=s\) for \(s\le2\) and
\(2/p_s+(s-2)/p_s^2=1\) otherwise.
Hence \(Z_n/p_s^n\le C_1\sum_{k=0}^n(k+1)/p_s^k\le C_2\).
Thus \(h_n\ge\exp(-C_2p_s^n)\ge R\exp(-Cp_s^n)\) after adjusting \(C\).
\end{proof}

\subsection{Minimax optimality and query complexity}
\label{sec:minimax}

We now combine the two separation bounds with the estimates of
Section~\ref{sec:conv}. For smooth functions, the key is to bound
the number of queries needed to enter the local convergence regime
uniformly over the class.

\begin{theorem}[Minimax error rates]\label{optimal}
There exist constants
\(0<c<C\), depending only on the parameters of the respective class, such
that for all sufficiently large \(n\),
\begin{align}
 (c/n)^n&\le\V_n(1)\le(C/n)^n,\label{nonsmooth}\\
 \exp(-C p_s^n)&\le\V_n(s)\le\exp(-c p_s^n),
 \qquad 1<s\le4,\label{smoothmin}
\end{align}
where \(p_s\) is given by \eqref{rate}.
Algorithm~\ref{alg:hermite} attains all these upper bounds without
knowledge of \(s\), with either the last query point
\(\alpha_{n-1}\) or the retained upper bound
\(U_{n-1}\) as output.
\end{theorem}

\begin{proof}
By Section~\ref{sec:instances}, a root separation of \(h\) gives
normalized error at least \(h/(2R)\) on one instance. Applying
Lemmas~\ref{lem:nonsmoothlower} and~\ref{lem:smoothlower} and
absorbing the factor \(1/2\) into the constants gives the lower bounds.

Both outputs have absolute error at most \(KE_{n-1}\), since
\(0\le U_{n-1}-\opt\le D_{n-1}\le KE_{n-1}\).
For \(s=1\), \eqref{sum} gives \(E_{n-1}\le R(C/(n-1))^{n-1}\)
for \(n\ge2\). Increasing \(C\) absorbs the factor \(K\) and the index shift.

For \(s>1\), \eqref{uniform} makes the Taylor bounds in the proof of
Theorem~\ref{smooth} uniform over \(\class_s\).
Thus \eqref{safe} and \eqref{rec} hold before termination whenever
\(\max\{t_{k-1},t_k\}\le\delta\), with a common radius \(\delta>0\)
and a common constant \(C_*\) in \eqref{rec}. Choose \(B>0\) with \(C_*B^{1-s}\le1\).
Since \(E_0\le R\), \eqref{tail} ensures both this residual bound and
\(BE_k\le e^{-1}\) for all \(k\ge k_0\), with \(k_0\) independent of \(F\).
The induction in Theorem~\ref{smooth} now yields
\(E_{n-1}\le C\exp(-cp_s^{n-1})\) uniformly, proving \eqref{smoothmin}
after adjusting \(c\).
\end{proof}

\begin{remark}[Why the bounds match]
For \(s=1\), concavity bounds the total variation of the supporting
slopes along any strictly monotone sequence of residuals.
In Theorem~\ref{global} this yields a uniform bound on the sum of
the error ratios. Their product is therefore at most \((C/n)^n\).
Conversely, Lemma~\ref{lem:nonsmoothlower} divides the available
slope change into \(n+1\) equal shares. Each query leaves a residual
scale at least \(c/n\) times the preceding scale. The two bounds thus
give the same leading term \(n\log n\) in the negative log error.

For \(s>1\), the interpolation bound \eqref{rec} and the
perturbation size \eqref{scale} involve the same powers:
\[
\begin{array}{c@{\qquad}c@{\qquad}c}
 & \text{Bound on } E_{k+1} & \text{Perturbation } \varphi_k(0)\\[2pt]
 1<s\le2 & C E_k^s & B^s\\
 2<s\le4 & C E_k^2 E_{k-1}^{s-2} & B^2 A^{s-2}.
\end{array}
\]
The factor \(\eta_k\) in \(h_k=\eta_k\varphi_k(0)\) contributes
only an \(O(k+1)\) term to the logarithmic recurrence and hence
does not change \(p_s\). For \(s>2\), both proofs give the same
characteristic equation \(p^2=2p+s-2\).

In Lemma~\ref{lem:smoothlower}, \(B\) and \(A\) are the two
smallest residual magnitudes in the entire query history augmented by
two copies of \(r_0\). They need not come from the last two queries.
Yet the method attains the resulting rate using only the two most
recent evaluations to choose its next query.
\end{remark}

\begin{remark}[Comparing the two outputs]\label{rm:outputs}
Fix \(1<s\le4\). Let \(e_n^\alpha\) and \(e_n^U\) denote the
worst-case normalized errors of \(\alpha_{n-1}\) and \(U_{n-1}\),
respectively, over \(\class_s\) and all admissible oracle replies.
By Theorem~\ref{optimal}, both negative log errors grow as
\(\Theta(p_s^n)\), yet \(e_n^U=o(e_n^\alpha)\).
Indeed, for \(q=\min\{s,2\}\), the uniform Taylor bound used in
Theorem~\ref{optimal} gives, for all sufficiently large \(n\),
\[
 0\le U_{n-1}-\opt\le D_{n-1}\le C E_{n-1}^{q}
 \quad\Longrightarrow\quad
 e_n^U\le C R^{q-1}(e_n^\alpha)^q.
\]
The claim follows since \(q>1\) and \(e_n^\alpha\to0\).
\end{remark}

\begin{remark}[Certified intervals]\label{rm:interval}
The minimax rates in Theorem~\ref{optimal} also hold for the width
of a certified interval containing \(\opt\), normalized by \(R\).
Indeed, the midpoint of any such interval has error at most half
its width. Conversely, after \(n\) queries the interval
\([L_{n-1},U_{n-1}]\) of Section~\ref{sec:method} has width at most
\((K-1)E_{n-1}\).
\end{remark}

An error bound for a prescribed budget does not by itself tell the
method when to stop if \(s\) is unknown. Suppose \(m,M,R\) are known.
At the first query for which
\begin{equation}\label{stop}
 U_k-L_k\le R\varepsilon,
\end{equation}
return \(U_k\), with immediate return at an exact root. The interval
certifies the accuracy of this output without using \(s,r\), or \(L\).

\begin{corollary}[Minimax query complexity]
\label{cor:querycomplexity}
Let \(\mathcal N_*(\varepsilon,s)\) be the smallest query budget for which
a deterministic algorithm guarantees normalized error at most
\(\varepsilon\) over \(\class_s\). Then
\[
 \mathcal N_*(\varepsilon,s)=\begin{cases}
 \displaystyle (1+o(1))\frac{\log(1/\varepsilon)}
 {\log\log(1/\varepsilon)},&s=1,\\[6pt]
 \displaystyle\frac{\log\log(1/\varepsilon)}{\log p_s}
 +O(1),&1<s\le4,
 \end{cases}
 \qquad(\varepsilon\downarrow0).
\]
Fix either \(\alpha_{n-1}\) or \(U_{n-1}\) as the output of
Algorithm~\ref{alg:hermite}. Let \(\mathcal N_{\rm H}\) denote the
smallest budget giving this guarantee for the chosen output.
Let \(\mathcal N_{\rm cert}\) be the worst-case number of queries
used by \eqref{stop}, including the terminating query.
For \(\mathcal N\in\{\mathcal N_{\rm H},\mathcal N_{\rm cert}\}\),
as \(\varepsilon\downarrow0\),
\[
 \frac{\mathcal N(\varepsilon,1)}{\mathcal N_*(\varepsilon,1)}\to1,\qquad
 0\le\mathcal N(\varepsilon,s)-\mathcal N_*(\varepsilon,s)\le C_s
 \quad(1<s\le4),
\]
where \(C_s\) depends only on the class parameters.
\end{corollary}

\begin{proof}
A rule that stops within \(n\) queries can be run with budget \(n\)
by retaining its output and ignoring any further replies. Hence
\(\mathcal N\ge\mathcal N_*\) in both cases.

Let \(T=\log(1/\varepsilon)\). Both fixed outputs have error at
most \(KE_{n-1}\), and the interval width is at most
\((K-1)E_{n-1}\) by Remark~\ref{rm:interval}. Thus the uniform
upper estimates for \(KE_{n-1}/R\) in the proof of
Theorem~\ref{optimal} suffice for both budgets. In particular,
if the width bound holds at query \(n\) of the uninterrupted run,
the certified rule stops no later than that query.

For \(s=1\), \eqref{nonsmooth} implies that \(n=\mathcal N_*\)
must satisfy \(n\log(n/c)\ge T\), while any sufficiently large
\(n\) with \(n\log(n/C)\ge T\) suffices for both budgets.
Both thresholds are asymptotic to \(T/\log T\).

For \(s>1\), \eqref{smoothmin} requires \(Cp_s^n\ge T\), whereas
\(cp_s^n\ge T\) suffices, after adjusting constants. Thus for
sufficiently small \(\varepsilon\),
\[
 \frac{\log T-\log C}{\log p_s}
 \le\mathcal N_*(\varepsilon,s)
 \le\mathcal N(\varepsilon,s)
 \le\left\lceil\frac{\log T-\log c}{\log p_s}\right\rceil .
\]
The difference is at most \(1+\log(C/c)/\log p_s\).
\end{proof}

The benchmark \(\mathcal N_*\) allows the algorithm to know the
smoothness class and requires only an accurate estimate.
For each fixed \(1<s\le4\), the stopping rule \eqref{stop} also certifies
the accuracy of \(U_k\) without knowing \(s,r,L\), at a cost of
at most a constant number of additional queries.

\begin{corollary}[Minimax optimality of classical
Newton iteration]\label{cor:newtonoptimal}
For \(1\le s\le4\), classical Newton iteration,
with either the last query point \(\alpha_{n-1}\)
or the Newton estimate \(N_{n-1}\) as output,
attains the minimax error rate on \(\class_s\)
if and only if \(s\le2\).
\end{corollary}

\begin{proof}
Setting \(\delta_k=0\) in \eqref{update} recovers Newton iteration.
Indeed, \(\alpha_1=N_0\ge\opt\) and induction gives
\(\opt\le N_k\le\alpha_k=N_{k-1}\) for \(k\ge1\).
Thus \(U_{n-1}=N_{n-1}=\alpha_n\) and \(r_k=q_k\) before termination.

For \(s=1\), \eqref{sum} follows from the Newton--Dinkelbach
inequality \cite[Lemma~3.1]{dad}. For \(k\ge1\) with \(E_{k+1}>0\),
\[
 \frac{t_{k+1}}{t_k}\le 1-\frac{g_{k+1}}{g_k}
 \le \log\frac{g_k}{g_{k+1}}.
\]
Summing gives \(\sum_{k\ge1:E_k>0}r_k\le K\log K\) by \eqref{lip},
and \(r_0\le K\) when defined.

For \(1<s\le4\), \eqref{uniform} and Taylor's theorem give
\(E_{k+1}=D_k\le CE_k^{\min\{s,2\}}\) locally with uniform constants.
Lemma~\ref{geom} applies with \(\delta_k=0\), so the argument in
Theorem~\ref{optimal} gives a uniform error bound
\(R\exp(-c\min\{s,2\}^n)\) for both outputs for all large \(n\).
This proves optimality for \(1<s\le2\).

For \(2<s\le4\), take the base function of Lemma~\ref{lem:smoothlower}
with intercept shifted so that \(0<\alpha_0-\opt<\min\{R,r/M\}\).
The Newton iterates decrease to \(\opt\), so \(|y_k|<r\) throughout.
Here \(\psi(y)=\opt-\ell y-dy^2\), giving
\(E_{k+1}=dy_k^2\sim(d/\ell^2)E_k^2\).
For \(w_k:=-\log E_k\to\infty\), this gives
\(|w_{k+1}-2w_k|\le C\) eventually. Starting at \(w_k>C\)
and iterating gives \(w_n=\Theta(2^n)\), so both \(E_{n-1}\)
and \(E_n\) are \(\exp(-\Theta(2^n))\).
Since \(p_s>2\), neither attains the rate in \eqref{smoothmin}.
\end{proof}

\begin{remark}[Query savings over classical Newton iteration]
For \(2<s\le4\), the uniform quadratic upper bound and the example
in the preceding proof give the worst-case query complexity
\(\mathcal N_{\rm N}(\varepsilon,s)=\log\log(1/\varepsilon)/\log 2+O(1)\)
for either Newton output. Thus, by Corollary~\ref{cor:querycomplexity},
\[
 \lim_{\varepsilon\downarrow0}
 \frac{\mathcal N_{\rm H}(\varepsilon,s)}{\mathcal N_{\rm N}(\varepsilon,s)}
 =\lim_{\varepsilon\downarrow0}
 \frac{\mathcal N_{\rm cert}(\varepsilon,s)}{\mathcal N_{\rm N}(\varepsilon,s)}
 =\frac{\log 2}{\log p_s}.
\]
At \(s=4\), the asymptotic reduction in worst-case queries relative
to classical Newton iteration is about \(31\%\).
\end{remark}

\section{Minimax optimality in fractional programming}
\label{sec:fp}

Let \(X\ne\varnothing\), let \(0<m\le g(x)\le M\) on \(X\), and
assume all parametric minima are attained. Consider
\begin{equation}\label{fp}
 \inf_{x\in X}\frac{f(x)}{g(x)},\qquad
 F(\alpha):=\min_{x\in X}\{f(x)-\alpha g(x)\}.
\end{equation}
Then \(F\) is concave, and comparison at minimizers for two
parameters gives \eqref{lip}. Its root \(\opt\) is the optimal ratio,
attained by every parametric minimizer at \(\opt\).

We retain the deterministic model of Section~\ref{sec:lower}.
At \(\alpha_k\) the oracle returns a parametric minimizer \(x_k\)
and the values \(f(x_k),g(x_k)\). These replies are the algorithm's
only source of information about \(f,g\). They give
\[
 y_k=f(x_k)-\alpha_k g(x_k),\qquad
 -g_k=-g(x_k)\in\partial^+F(\alpha_k),\qquad
 N_k=\frac{f(x_k)}{g(x_k)}.
\]
Thus \(U_k\) in \eqref{best} is the best observed feasible ratio.
After \(n\) queries we measure the normalized gap \((U_{n-1}-\opt)/R\)
in the worst case over all programs in the class and all choices
of parametric minimizers.

The scalar upper bounds apply immediately. For a lower bound,
two programs could agree on all observed values and supergradients
of \(F\) yet return different minimizers. We construct programs
for which the scalar replies uniquely determine those minimizers.

\begin{theorem}\label{thm:fp}
Over fractional programs with \(F\in\class_s\), the minimax normalized
objective gap has the rates in Theorem~\ref{optimal} when algorithms
may use all previously returned minimizers.
Algorithm~\ref{alg:hermite} attains the upper bounds with one
parametric subproblem solve per query.
For every deterministic algorithm in this oracle model and every
budget \(n\), the lower bounds are
witnessed by two indistinguishable instances on a fixed compact
interval in \((0,\infty)\), with continuous convex numerators and
\(g(x)=x\). At every queried parameter the two subproblems have
the same unique minimizer.
\end{theorem}

\begin{proof}
The upper bounds follow from Theorem~\ref{optimal} for \(U_{n-1}\).
To realize a prescribed value function with \(g(x)=x\), we need
\(f(x)-\alpha x\ge F(\alpha)\) for every \(\alpha\).
Taking the smallest such value at each \(x\) gives
\[
 f(x):=\sup_{\alpha\in\R}\{F(\alpha)+\alpha x\}
      =\sup_{y\in\R}\{y+x\psi(y)\}.
\]
The affine tails in Lemmas~\ref{lem:nonsmoothlower}
and~\ref{lem:smoothlower} allow us to fix the feasible set before
the queries are chosen. In each construction the left and right
slopes are \(-1/M_0\) and \(-1/m_0\), respectively, with
\(m\le m_0<M_0\le M\). Set \(X=[m_0,M_0]\).
The slopes in \(y\) are \(1-x/M_0\ge0\) on the left tail and
\(1-x/m_0\le0\) on the right. Thus the supremum is a maximum over
the compact interval between the tails, so \(f\) is finite,
continuous, and convex on \(X\).

For \(\alpha=\psi(y)\) and \(v\in\partial^+\psi(y)\), the slope
bounds give \(x:=-1/v\in X\). The supporting inequality gives
\(t+x\psi(t)\le y+x\alpha\) for all \(t\).
Thus \(f(x)=y+x\alpha\), while \(f(z)\ge y+z\alpha\) for every \(z\in X\).
Consequently,
\[
 \min_{z\in X}\{f(z)-\alpha z\}=f(x)-\alpha x=y=F(\alpha).
\]

Fix any deterministic algorithm for \eqref{fp}. Simulate its query
rule using a scalar oracle by translating each reply \((y_k,-g_k)\) into
\[
 x_k=g_k,\qquad f(x_k)=y_k+\alpha_k x_k,\qquad g(x_k)=x_k.
\]
Extend the simulated query rule arbitrarily to histories that do
not correspond to admissible fractional programs. Apply
Lemma~\ref{lem:nonsmoothlower} or Lemma~\ref{lem:smoothlower}
to this scalar algorithm.
In both constructions \(\psi\) is differentiable at every observed
\(y_k\), so \(F\) is differentiable at \(\alpha_k\). Any minimizer \(z\) at \(\alpha_k\)
satisfies \(-z\in\partial^+F(\alpha_k)\), hence
\(z=-F'(\alpha_k)=-1/\psi'(y_k)=g_k\).
Thus the two instances give identical replies, including the unique
minimizers, at every query.

An arbitrary root estimate could lie midway between the two roots.
The best observed feasible ratio must be feasible on both instances.
If their optimal ratios are \(\alpha_-^*<\alpha_+^*\), then
\(U_{n-1}\ge\alpha_+^*\), so
\(U_{n-1}-\alpha_-^*\ge\alpha_+^*-\alpha_-^*\).
Dividing by \(R\) gives the claimed lower bounds.
\end{proof}

The stopping rule \eqref{stop} certifies \(U_k-\opt\le R\varepsilon\)
with one parametric solve per query. Applying the argument of
Corollary~\ref{cor:querycomplexity} to Theorem~\ref{thm:fp} gives
the same relative guarantee for \(s=1\) and additive guarantee
for \(s>1\), now measured against the optimal worst-case number
of solves for the best observed feasible ratio.

\section{Convergence of query points from above and below}
\label{sec:examples}

Each feasible ratio \(N_k\) bounds \(\opt\) from above, but the
queries can approach \(\opt\) from either side. To illustrate the
signed asymptotic law in Corollary~\ref{sign}, consider two problems
on \(X=[1/2,2]\) with \(g(x)=x\) and
\begin{equation}\label{examples}
 f_A(x):=\frac{x^3+2}{3},\qquad
 f_B(x):=\frac{11x+9x^{-2/3}}{5}-3.
\end{equation}
In both cases, strict convexity and \(f(1)=f'(1)=1\) give
\(f(x)\ge x\), with equality only at \(x=1\). Thus \(x^*=\opt=1\).
For \(\alpha\) near \(1\), the parametric minimizers are interior,
so \(f'(x)=\alpha\) gives
\[
 x_A(\alpha)=\sqrt{\alpha},\qquad
 x_B(\alpha)=\left(\frac{11-5\alpha}{6}\right)^{-3/5}.
\]
Substitution into \eqref{fp} and inversion yield
\[
 \psi_A(y)=(1-3y/2)^{2/3},\qquad
 \psi_B(y)=\frac{11}{5}-\frac65(1+y/3)^{5/2}.
\]

Both inverses satisfy \(\psi'(0)=-1\) and \(\psi''(0)=-1/2\),
so \eqref{newton} gives the same leading Newton error
\(N_k-1\sim E_k^2/4\).
However, \(\psi_A^{(4)}(0)=-7/2\) and \(\psi_B^{(4)}(0)=1/72\).
Unless the method terminates finitely, Corollary~\ref{sign} gives
\begin{equation}\label{limits}
 \gamma_k:=\frac{\alpha_{k+1}-1}{E_k^2 E_{k-1}^2}
 \longrightarrow
 \begin{cases}
  7/48,&\text{in Problem~A},\\
  -1/1728,&\text{in Problem~B}.
 \end{cases}
\end{equation}

We check \eqref{limits} numerically.
Table~\ref{tab:orders} reports \(\gamma_k\) and the observed order
\[
 \widehat p_k:=\frac{\log(E_{k+1}/E_k)}{\log(E_k/E_{k-1})}.
\]
We ran Algorithm~\ref{alg:hermite} from \(\alpha_0=5/4\) using
the closed-form minimizers and 2200 decimal digits of precision.

\begin{table}[H]
\centering
\caption{Signed error coefficients \(\gamma_k\) and
observed orders \(\widehat p_k\) for the two problems in
\eqref{examples}. The last row gives the limits
predicted by Corollary~\ref{sign}.}
\label{tab:orders}
\begin{tabular*}{\linewidth}
{@{\extracolsep{\fill}}ccccc@{}}
\toprule
 & \multicolumn{2}{c}{Problem A}
 & \multicolumn{2}{c}{Problem B}\\
\cmidrule(lr){2-3}\cmidrule(l){4-5}
 \(k\) & \(\gamma_k\) & \(\widehat p_k\)
 & \(10^3\gamma_k\) & \(\widehat p_k\)\\
\midrule
 1 & 0.10171588 & 3.17700 & \(-0.70952527\) & 5.27821\\
 2 & 0.14304170 & 2.59327 & \(-0.58582261\) & 2.39253\\
 3 & 0.14583310 & 2.77043 & \(-0.57870370\) & 2.83630\\
 4 & 0.14583333 & 2.72191 & \(-0.57870370\) & 2.70514\\
 5 & 0.14583333 & 2.73478 & \(-0.57870370\) & 2.73933\\
 6 & 0.14583333 & 2.73132 & \(-0.57870370\) & 2.73010\\
\midrule
 Limit & 0.14583333 & 2.73205 & \(-0.57870370\) & 2.73205\\
\bottomrule
\end{tabular*}
\end{table}

In both problems \(\widehat p_k\) oscillates around \(1+\sqrt3\).
As predicted by \eqref{limits}, the query points approach \(1\)
from above in Problem~A and from below in Problem~B.
In Problem~B, every computed query point from \(\alpha_2\) onward satisfies \(\alpha_k<1\), while
\(N_k>1\) since \(x_B(\alpha_k)\ne1\).

\section{Conclusion}

For \(1\le s\le2\), classical Newton iteration attains the minimax
rates among deterministic methods with access to the entire query
history. For \(2<s\le4\), our safeguarded inverse Hermite method
improves on Newton iteration and attains the optimal rates using
only the two most recent evaluations to choose the next query.
Given \(m,M,R\), the method certifies the accuracy of its upper
bound without knowing \(s\). For each fixed \(1<s\le4\), this
requires at most a constant number of queries beyond the minimax
budget.
In fractional programming, this certificate bounds the gap between
the best observed feasible ratio and the optimal value.

\section*{Disclosure on AI Use}
The authors used ChatGPT as an aid in mathematical reasoning and verification,
and manuscript preparation.
The authors independently verified all mathematical results.
The authors assume responsibility for all content.

\end{document}